\documentclass[a4paper]{article}

\usepackage[
  top=1.4in,
  bottom=1.3in,
  left=1.45in,
  right=1.45in
]{geometry}
\usepackage{amsfonts}
\usepackage{amsmath}
\usepackage{amsthm,amssymb}
\usepackage{CJK,graphicx}
\usepackage{amscd}
\usepackage{amssymb}
\usepackage{mathrsfs}
\usepackage[all,cmtip]{xy}
\usepackage{lmodern}
\usepackage[Symbol]{upgreek}
\usepackage{bm}
\usepackage{eucal}
\usepackage[nopar]{lipsum}
\usepackage{rotating}
\usepackage{tikz}
\usepackage{calc}
\usepackage{tikz-cd}
\usepackage{mathabx}
\usepackage{tikz-3dplot}
\usepackage{hyperref}
\usetikzlibrary{calc}
\usetikzlibrary{decorations.markings,arrows}
\usetikzlibrary{shapes.geometric}
\usepackage{lipsum}
\usepackage{makecell}
\usepackage{times}

\newsavebox\CBox
\newcommand\hcancel[2][0.5pt]{%
	\ifmmode\sbox\CBox{$#2$}\else\sbox\CBox{#2}\fi%
	\makebox[0pt][l]{\usebox\CBox}%
	\rule[0.5\ht\CBox-#1/2]{\wd\CBox}{#1}}
\newtheorem{theorem}{Theorem}
\newtheorem{corollary}[theorem]{Corollary}

\newtheorem{proposition}[theorem]{Proposition}

\newtheorem{remark}[theorem]{Remark}

\numberwithin{equation}{section}

\begin{document}
	
\title{\textbf{Packing integral Lagrangian tori}}\author{Shah Faisal}

\date{}\maketitle

\begin{abstract}
Let $(M,\omega)$ be a closed monotone toric symplectic manifold, with $\omega$ scaled so that $[\omega]=c_1(M)$. We prove that every integral Lagrangian torus in $M$ intersects the monotone toric fiber non-trivially. In particular, this holds for every monotone Lagrangian torus in $M$. Thus, the monotone toric fiber forms a maximal integral packing of $M$,
extending the results of Hind--Kerman \cite{hkp} and Boustany \cite{bp}. The proof uses an upper bound for the aspherical Lagrangian capacity of Liouville domains with vanishing first Chern class, established in joint work with Yin Li \cite{fll}.
\end{abstract}

\section{Background}
Let $(M,\omega)$ be a closed symplectic manifold of dimension $2n$.
We say $(M,\omega)$ is \textit{monotone} if
$[\omega]=\lambda c_1(TM)$ in $H^2(M;\mathbb{R})$ for some
$\lambda>0$. Whenever $(M,\omega)$ is monotone, we rescale $\omega$
so that $[\omega]=c_1(TM)$. For a closed Lagrangian submanifold $L\subset M$, let
\[
\omega_L: \pi_2(M,L)\to \mathbb{R},
\qquad
\mu_L: \pi_2(M,L)\to \mathbb{Z}
\]
denote the homomorphisms induced by the symplectic area and Maslov class, respectively.
We call $L$ \textit{integral} if every disk in $M$ with boundary on $L$ has integer symplectic area, that is, if $\omega_L(\pi_2(M,L))\subset\mathbb{Z}$.
We call $L$ \textit{monotone} if for every $A\in\pi_2(M,L)$
\[
\omega_L(A)=\frac{1}{2}\mu_L(A).\]
Since the Maslov index is even for an orientable
Lagrangian, every orientable monotone Lagrangian 
is integral.

We will also use the \textit{aspherical Lagrangian capacity} introduced
in \cite{fll}. For a closed Lagrangian submanifold $L\subset M$,
its minimal symplectic area is defined as
\[
A_{\min}(L;M):=\inf_{\substack{A\in\pi_2(M,L)\\ \omega_L(A)>0}}\omega_L(A)\in [0,\infty].
\]
 The aspherical
Lagrangian capacity of $(M,\omega)$ is defined by 
\[
C^{\mathrm{AL}}(M,\omega):=\sup_{L\subset M} A_{\min}(L;M),
\]
where the supremum is taken over all closed, oriented, aspherical
Lagrangian submanifolds that admit a spin structure. Such a
Lagrangian is called \textit{extremal} if
$A_{\min}(L;M)=C^{\mathrm{AL}}(M,\omega)$.

A \textit{packing by integral Lagrangian tori} is a collection $\{L_i\}$ of
pairwise disjoint integral Lagrangian tori in $(M,\omega)$.
A packing $\{L_i\}$  is \textit{maximal} if every integral Lagrangian torus
in $M$ intersects at least one member of this collection.

In the case of closed monotone symplectic manifolds, the problem of
finding a maximal packing by integral Lagrangian tori has been studied
for
monotone symplectic del Pezzo surfaces. These are $S^2\times S^2$,
with each factor of area $2$, and the surfaces $\mathbb{D}_k$ for
$0\leq k\leq 8$, obtained from $\mathbb{CP}^2$ with projective
lines of area $3$ by blowing up $k$ disjoint balls of capacity $1$.
Hind and Kerman \cite{hkp} proved that the product of the equators
is a maximal integral packing of $S^2\times S^2$.
For $1\leq k\leq 5$, the blowups to obtain the surfaces $\mathbb{D}_k$ can be performed away from the
Clifford torus in $\mathbb{CP}^2$. So $\mathbb{D}_k$ contains the Clifford torus for $1\leq k\leq 5$. Boustany
\cite[Theorem 1.5]{bp} proved that the monotone Clifford torus
is a maximal integral packing of $\mathbb{D}_k$ for all $1\leq k\leq 5$. He also conjectured
the corresponding statement for $\mathbb{CP}^2$
\cite[Conjecture 1.7]{bp}. The case of $\mathbb{CP}^2$  follows from the fact that
every integral Lagrangian torus in $\mathbb{CP}^2$ is monotone
\cite[Theorem 4.5]{bp} and that every monotone Lagrangian torus
in $\mathbb{CP}^2$ intersects the Clifford torus
\cite[Corollary 15]{fll}.

Other related results bound the number of pairwise disjoint Lagrangians.
For certain closed monotone symplectic manifolds, Entov--Polterovich
\cite[Theorems 1.4(iii) and 1.25]{eph} give an upper bound on the
number of pairwise disjoint heavy Lagrangians. In the setting of Milnor fibres, Seidel
\cite[Theorem 1.6 and Example 1.9]{sp} gives bounds for 
 pairwise disjoint Lagrangian spheres. In particular, the Milnor
fibre of an $A_m$-singularity of odd complex dimension $n\geq 3$
contains at most $\lfloor(m+1)/2\rfloor$ pairwise disjoint Lagrangian
spheres, and this bound is sharp. For further packing and nonpacking
results, see Hicks--Mak \cite{hmp}, Hind--Kerman \cite{hkp2},
Hind--Zhang \cite{hzp}, Polterovich--Shelukhin \cite{psp}, Kawamoto \cite{kp},  and
Brendel--Kim \cite{bkp}.

In this paper, we prove that the monotone toric fiber is a maximal
integral packing of every closed monotone toric manifold.
More generally, we prove that every closed integral aspherical Lagrangian
submanifold that admits a spin structure intersects the monotone toric fiber.
Our result recovers the theorem of Hind and Kerman and gives a
direct proof for $\mathbb{CP}^2$ and for $\mathbb{D}_k$ with
$1\leq k\leq 3$. The cases $k=4,5$ are not toric, and hence our theorem does not apply directly, but they also follow from our theorem by reducing the problem to the one-point blowup \cite[Proposition 4.4]{bp}.

\section{Main results}

Let $(M,\omega, \mu)$ be a closed monotone toric manifold, with
$[\omega]=c_1(TM)$. The moment polytope $\mu(M)$ has a unique interior lattice point whose fiber
$T_{\mathrm{mon}}$ under the moment map is the only integral toric fiber, and it is monotone. Translate the moment map $\mu$ so that the monotone fiber is $T_{\mathrm{mon}}=\mu^{-1}(0)$. The following theorem says that $0\in\mu(L)$ for every integral Lagrangian torus $L\subset M$. Thus $\{T_{\mathrm{mon}}\}$ is a maximal integral packing of $M$.

\begin{theorem}\label{main-theorem}
Let $(M,\omega, \mu)$ be a closed monotone toric manifold, with
$[\omega]=c_1(TM)$, and let $T_{\mathrm{mon}}$ be the monotone fiber. Every closed aspherical Lagrangian $L\subset M$ which is integral and spin intersects the monotone toric fiber $T_{\mathrm{mon}}$ non-trivially. In particular,  every monotone Lagrangian torus has non-trivial intersection with $T_{\mathrm{mon}}$. \end{theorem}

Since symplectomorphisms preserve integrality and monotonicity of Lagrangians, applying
the theorem to $\phi^{-1}(L)$ shows that $L$ also intersects
$\phi(T_{\mathrm{mon}})$ for every symplectomorphism $\phi:M\to M$.

By Evans--Lekili {\cite[Corollaries 1.3.1 and  7.2.1]{elm}}, 
the monotone toric fiber split-generates the monotone Fukaya category of $(M,\omega)$. It follows that if the self-Floer cohomology of a monotone Lagrangian torus with some $\mathbb{C}^*$-local system does not vanish, then it must intersect the monotone toric fiber. However, it is not known if every monotone Lagrangian torus admits such a local system. Our proof of Theorem \ref{main-theorem} is not based on establishing this non-vanishing. Moreover, it extends \cite[Corollary 15]{fll}, which states that every monotone Lagrangian torus in $\mathbb{CP}^n$ intersects the monotone Clifford torus. See Entov--Polterovich
\cite[Theorem 1.11 and Theorem 1.4(iii)]{eph}, Ritter--Smith \cite[Theorem 12.18]{rsm}, and  Leclercq--Zapolsky \cite{lzh} for other
conditions that ensure an intersection with the monotone
toric fiber.

We outline our proof. Let $d$ be the number of facets of the moment polytope of $M$. By the Delzant construction, $M$ is
equivariantly symplectomorphic to a symplectic quotient of a regular level set $Z\subset\mathbb{C}^d$ of the moment map corresponding to a Hamiltonian torus action on $\mathbb{C}^d$. We identify
$M$ with this quotient. We show that $Z$ lies on the boundary
of an ellipsoid $E\subset \mathbb{C}^d$. The monotone toric fiber lifts
to the diagonal product torus on the boundary of $E$, whose circle factors all have area $1$.

Now let $L\subset M$ satisfy the hypotheses of
Theorem \ref{main-theorem}. Its lift $\widetilde L\subset Z$
is a closed aspherical spin Lagrangian with the
same minimal symplectic area as $L$. Since $L$ is integral,
we have $A_{\mathrm{min}}(\widetilde L;E)\geq 1$.
The computation of the aspherical Lagrangian capacity
\cite[Corollary 12]{fll} gives $C^{\mathrm{AL}}(E)=1$, so $\widetilde L$ is extremal. The ellipsoid intersection
theorem {\cite[Corollary 14]{fll}} now forces $\widetilde L$ to meet
the diagonal product torus. Projecting an intersection point gives a point
of $L\cap T_{\mathrm{mon}}$.

\begin{corollary}\label{ball-embedding-capacity}
Let
$
T_s=S^1(s)\times \cdots \times S^1(s) \subset \mathbb{C}^n$ be the product Lagrangian torus
whose circle factors have area $s$. For $1\leq a_1\leq\cdots\leq a_n$,  define
\[
c_{\mathrm{Cl}}(a_1,\ldots,a_n)
:=
\inf\left\{
r>0:
E^{2n}(a_1,\ldots,a_n)
\overset{\mathrm{symp}}{\to}
B^{2n}(r)\setminus T_{r/(n+1)}
\right\}.
\]
Then
\[
c_{\mathrm{Cl}}(a_1,\ldots,a_n)
\geq
(n+1)\left(\sum_{j=1}^n\frac{1}{a_j}\right)^{-1}
\]
with equality when $a_n\leq n/(n-1)$.
In particular, $c_{\mathrm{Cl}}(1,a)\geq 3a/(a+1)$ for every $a\geq 1$ and $c_{\mathrm{Cl}}(1,a)= 3a/(a+1)$ for every $1\leq a\leq 2$.
\end{corollary}

\begin{proof}[Proof of Corollary \ref{ball-embedding-capacity}]
Let $s=r/(n+1)$. Suppose there exists a symplectic embedding 
\[\Phi: E^{2n}(a_1,\ldots,a_n) \to
B^{2n}(r)\setminus T_{s}.\]
 Note that we have the symplectic inclusion $\iota: (B^{2n}(r),\omega_{\mathrm{std}})\to (\mathbb{CP}^n, r\omega_{\mathrm{FS}})$, where the area of complex lines is $r$, and the product torus $\iota(T_s)$ is the monotone Clifford
torus in $\mathbb{CP}^n$. Thus, we get a symplectic embedding 
\[\Phi: E^{2n}(a_1,\ldots,a_n)
\to
\mathbb{CP}^n\setminus \iota(T_s).\]
If
\[
s\sum_{j=1}^n\frac{1}{a_j}<1,
\]
then $T_s$ lies in the interior of $E^{2n}(a_1,\ldots,a_n)$ and $\Phi (T_s)$ is a Lagrangian torus in $\mathbb{CP}^n$ which is integral after rescaling the symplectic form by $1/s$. This integral torus does not intersect the monotone Clifford torus $\iota(T_s)$. This contradicts Theorem \ref{main-theorem}. 

When $a_n\leq n/(n-1)$, then for any 
\[r>(n+1)\left(\sum_{j=1}^n\frac{1}{a_j}\right)^{-1}\]
we have an inclusion 
\[E^{2n}(a_1,\ldots,a_n)
\to B^{2n}(r)\setminus T_{r/(n+1)}.\]
Taking the infimum over $r$ gives the result.
\end{proof}
\begin{remark}
The argument of Corollary \ref{ball-embedding-capacity} applies to
the complement of the monotone toric fiber in any closed monotone
toric manifold $(M^{2n},\omega)$ with $[\omega]=c_1(TM)$. Namely, a
symplectic embedding
\[
E^{2n}(a_1,\ldots,a_n)\hookrightarrow M\setminus T_{\mathrm{mon}}
\]
can exist only if
\[
\sum_{j=1}^n \frac{1}{a_j}\geq 1.
\]
Taking $a_1=\cdots=a_n$ recovers a bound on the Gromov width of the complement of 
$T_{\mathrm{mon}}$
\[
w_G(M\setminus T_{\mathrm{mon}})\leq n.
\]
The equality holds for $\mathbb{CP}^n$; see the discussion following Biran--Cornea \cite[Corollary 1.2.5]{bc}. For the toric del Pezzo surfaces treated in Hind--Kerman \cite{hkp} and Boustany \cite{bp}, it follows
similarly from the corresponding maximal integral packing results there.
\end{remark}
\begin{corollary}
Let $P(a_1,\dots,a_n)$ be the product of open disks of areas
$0<a_1\leq\cdots\leq a_n$. Let $S^2(r)$ denote the symplectic two-sphere of total area $r$, and let 
\[L_{\mathrm{eq}}\subset \overbrace{S^2(r)\times\cdots\times S^2(r)}^{n \text{ times}} \] be the
product of equators. If there is a symplectic embedding
\[
P(a_1,\ldots,a_n)
\overset{\mathrm{symp}}{\to } 
S^2(r)\times\cdots\times S^2(r)\setminus L_{\mathrm{eq}},
\]
then $r\geq 2a_1$. When $a_n\leq 2a_1$, such an embedding exists
if and only if $r\geq 2a_1$.
\end{corollary}
In dimension four, this corollary follows from
Hind--Kerman \cite[Theorem 1.1]{hkp}. Our theorem gives
the same sharp obstruction in every dimension.
\begin{proof}
Let $\omega_r$ be the split
symplectic form on 
\[\overbrace{S^2(r)\times \cdots \times S^2(r)}^{n \text{ times}}.\]
 Suppose that
\[
\varphi:P(a_1,\ldots,a_n)\hookrightarrow
S^2(r)\times\cdots\times S^2(r)\setminus L_{\mathrm{eq}}
\]
is a symplectic embedding. Assume, for a contradiction, that
$r<2a_1$, and set $s=r/2$. Since $s<a_j$ for every $j$, the
product torus
\[
T_s=\overbrace{S^1(s)\times \cdots \times S^1(s)}^{n \text{ times}} 
\]
lies in $P(a_1,\ldots,a_n)$. Thus we get the Lagrangian torus 
\[\varphi(T_s)\subset S^2(r)\times\cdots\times S^2(r)\]
in the complement of $L_{\mathrm{eq}}$. 
Rescale the symplectic form on $M_r:=S^2(r)\times\cdots\times S^2(r)$ by $1/s$. Then each sphere factor
has area $2$, so
\[
[\omega_r/s]=c_1(TM_r).
\]
One can verify that $\varphi(T_s)$ is integral and has minimal symplectic area equal to $1$. 
The product of equators is the monotone toric fiber. Theorem \ref{main-theorem} therefore implies
that $\varphi(T_s)$ must intersects $L_{\mathrm{eq}}$, a contradiction.
Hence we must have $r\geq2a_1$.

For the converse, suppose that $a_n\leq2a_1$ and $r\geq2a_1$.
Then
\[
a_1\leq r/2,
\qquad
a_j\leq a_n\leq2a_1\leq r
\quad\text{for }j=2,\ldots,n.
\]
An open hemisphere of $S^2(r)$ is symplectomorphic to
$D^2(r/2)$, and a punctured sphere
$S^2(r)\setminus\{\infty\}$ is symplectomorphic to $D^2(r)$.
We can therefore embed $D^2(a_1)$ into an open hemisphere of
the first sphere and each remaining disk $D^2(a_j)$ into
the $j$th punctured sphere. Taking the product gives the
required embedding. Its image avoids $L_{\mathrm{eq}}$
because its first factor avoids the equator.
\end{proof}

In fact, the arguments in our proof of Theorem \ref{main-theorem} extend to give the following more general intersection result, from which 
Theorem \ref{main-theorem} follows as a special case.

\begin{theorem}\label{intersection-gen}
Let $(M,\omega,\mu)$ be a closed symplectic toric manifold of
dimension $2n$, and let $\Delta=\mu(M)$ be its moment polytope.
Suppose that $\Delta$ has $d$ facets, with primitive inward normal vectors
$v_1,\ldots,v_d\in\mathbb{Z}^n$. Write
\[
\Delta
=\bigl\{x\in(\mathbb{R}^n)^*:
  \ell_i(x)\geq 0 \text{ for } i=1,\ldots,d\bigr\},
\qquad
\ell_i(x)=\lambda_i+\langle x,v_i\rangle,
\]
where $\lambda_1,\ldots,\lambda_d\in\mathbb{R}$.
Then every closed aspherical Lagrangian $L\subset M$ that is spin
satisfies
\begin{equation}\label{areaestem}
A_{\min}(L;M)
\leq \max_{x\in\mu(L)}\min_{1\leq i\leq d}\ell_i(x)\leq \max_{x\in\Delta}\min_{1\leq i\leq d}\ell_i(x)<\infty.
\end{equation}
Equivalently, $\mu(L)$ intersects the set
\[
S_L=\bigl\{x\in\Delta:
  \ell_i(x)\geq A_{\min}(L;M) \text{ for every } i=1,\ldots,d\bigr\}\subset \Delta.\]

\end{theorem}

The estimate (\ref{areaestem}) is sharp for some $M$. For example, consider
$\mathbb{CP}^2$ with the Fubini--Study form scaled so that a
projective line has area $1$. The facet functions of its standard
moment triangle are $\ell_1(x,y)=x$, $\ell_2(x,y)=y$, and $\ell_3(x,y)=1-x-y$. All three are equal
to $1/3$ at the point $(1/3,1/3)$, whose fiber is the Clifford
torus $T_{\mathrm{Cl}}$. Also 
$A_{\min}(T_{\mathrm{Cl}};\mathbb{CP}^2)=1/3$ and thus equality
holds in (\ref{areaestem}). In fact, this estimate is sharp for any closed monotone toric manifold where the monotone toric fiber realizes the sharp value (cf. Remark \ref{Lag-cap-monotone}). 

The above theorem can also give no restriction on $\mu(L)$. Let
$\mathrm{Bl}_\epsilon\mathbb{CP}^2$ be the blow-up of $\mathbb{CP}^2$ 
at $[1:0:0]$ of capacity $0<\epsilon<1$. Suppose that
$\epsilon$ is irrational. A projective line that avoids the
blow-up point has area $1$, and the exceptional sphere has area
$\epsilon$. For any Lagrangian torus $L\subset \mathrm{Bl}_\epsilon\mathbb{CP}^2$,
these sphere classes give non-trivial classes in $\pi_2(\mathrm{Bl}_\epsilon\mathbb{CP}^2,L)$.
The image of the area homomorphism
\[
\omega_L:\pi_2(\mathrm{Bl}_\epsilon\mathbb{CP}^2,L)\longrightarrow\mathbb{R}
\]
therefore contains the subgroup $\mathbb{Z}+\epsilon\mathbb{Z}$. This subgroup
is dense in $\mathbb{R}$. Hence
\[
A_{\min}(L;\mathrm{Bl}_\epsilon\mathbb{CP}^2)=0.
\]
But in this case $S_L=\Delta$.

We next apply Theorem \ref{intersection-gen} to a packing problem in a family of nonmonotone toric symplectic
manifolds. Let $m\geq 2$
be an integer, and let $\mathbb{CP}^2(m+2)$ denote the complex
projective plane with the Fubini--Study form scaled so that
complex lines have area $m+2$. Let $Y_m$ be obtained from
$\mathbb{CP}^2(m+2)$ by blowing up the standard ball of capacity
$m$ centered at $[1:0:0]$. The manifold $Y_m$ is nonmonotone for $m\geq 2$. Let $\mu_m\colon Y_m\to\mathbb{R}^2$ be the induced moment map
 so that
\[
\mu_m(Y_m)
=\bigl\{(x,y) \in \mathbb{R}_{\geq 0}^2
  \mid m\leq x+y\leq m+2\bigr\}.
\]
The integral toric fibers are precisely
\[
\mu_m^{-1}(k,m+1-k),
\qquad k=1,\ldots,m.
\]
Boustany conjectured that these $m$ tori form a maximal
integral packing of $Y_m$ for every $m\geq 2$
\cite[Conjecture 1.8]{bp}. This would give examples of maximal
integral packings consisting of exactly $m$ tori for each
$m\geq 2$. Proposition \ref{counter-example} below shows that this conjecture fails for every $m \geq 2$.  The following intersection
result nevertheless holds. 
\begin{corollary}\label{main2}
Let $m\geq 2$ be an integer, and set
\[
\ell_m
=\bigl\{(t,m+1-t)\mid 1\leq t\leq m\bigr\}.
\]
Every integral Lagrangian torus $L\subset Y_m$ satisfies
\[
L\cap\mu_m^{-1}(\ell_m)\neq \emptyset .
\]
\end{corollary}

\begin{proof}[Proof of Corollary \ref{main2}]
We have
\[\Delta_m:=\mu_m(Y_m)=\{x\in \mathbb{R}^2_{\geq0}: f_i(x,y)\geq 0 \text{ for } i=1,2,3,4 \},\]
where the facet functions are
\[
f_1(x,y)=x,\qquad f_2(x,y)=y,\qquad
f_3(x,y)=x+y-m,\qquad f_4(x,y)=m+2-x-y.
\]
Note that $f_3+f_4=2$, so we have $\min_{1\leq i\leq 4}f_i(x,y)\leq 1$
at every point of $\Delta_m$. Thus, for any integral Lagrangian
torus $L\subset Y_m$, integrality and Theorem \ref{intersection-gen}
give
\[
1\leq A_{\min}(L;Y_m)
\leq \max_{(x,y)\in\mu_m(L)}\min_{1\leq i\leq 4}f_i(x,y)
\leq 1.
\]
Hence $A_{\min}(L;Y_m)=1$. 

One can see that 
\[
S_L=\bigl\{(x,y)\in\Delta_m:
             x\geq 1,\ y\geq 1,\ x+y=m+1\bigr\}
    =\ell_m.
\]
By Theorem \ref{intersection-gen}, $\mu_m(L)$ intersects $S_L$.
Thus $L\cap\mu_m^{-1}(\ell_m)\neq\emptyset$.
\end{proof}
The following proposition follows from Hicks--Mak \cite[Construction 1.1]{hmp}.
\begin{proposition}\label{counter-example}
For every integer $m \geq 2$, there exists an integral Lagrangian torus
in $Y_m$ disjoint from all the integral toric fibers
\begin{equation}\label{integral-fibers}
\mu_m^{-1}(k,m+1-k),
\qquad k=1,\ldots,m.	
\end{equation}

\end{proposition}

\begin{proof}
Write $\mu_m=(x,y)$ for the moment map of $Y_m$. Its image is
\[
\Delta_m
=
\bigl\{(x,y)\in\mathbb{R}_{\geq 0}^2
       \mid m\leq x+y\leq m+2\bigr\}.
\]
Under the change of coordinates
\[
(x',y')=(x,m+2-x-y),
\]
the moment polytope becomes
\[
\widetilde{\Delta}_m
=
\bigl\{(x',y')\in\mathbb{R}_{\geq 0}^2
       \mid y'\leq 2,\ x'+y'\leq m+2\bigr\},
\]
and the integral toric fibers lie over $(k,1)$ for $k=1,\ldots,m$.

Note that for sufficiently small  $\varepsilon>0$, 
the rectangle
\[
[0,m+\varepsilon)\times[0,1+\varepsilon)
\]
lies in  $\widetilde{\Delta}_m$ at the vertex $(0,0)$. Its preimage is the symplectic polydisk
\[P(m+\varepsilon,1+\varepsilon)\subset Y_m.\] The the integral
toric fibers (\ref{integral-fibers}) of  $Y_m$ are contained in this polydisk and lie over $(k,1)$ for $k=1,\ldots,m$.

By Hicks--Mak \cite[Construction 1.1]{hmp}, the polydisk contains
a Hamiltonian image $L$ of the product torus over $(1,1)$ that is
disjoint from all of the fibers over $(k,1)$ for $k=1,\ldots,m$. Also $L$ is integral in $Y_m$. This contradicts precisely the maximal packing assertion Boustany \cite[Conjecture 1.8]{bp} for each $m\geq 2$.
\end{proof}

Although Theorem \ref{main-theorem} follows from
Theorem \ref{intersection-gen}, we first give a complete proof in the
monotone case to illustrate the main idea. We then extend the argument
to prove Theorem \ref{intersection-gen}.
\vspace{0.5cm}

\textbf{Acknowledgements:} This work was conducted during my stay at
the Institute for Advanced Study for the Special Year in Conformally Symplectic Dynamics and Geometry. I  am very grateful to the institute for its hospitality.

I am very grateful to Georgios Dimitroglou Rizell and Urs Adrian Frauenfelder
for reading an earlier version of this article and for their helpful
feedback. I also thank Richard Hind for his feedback on an earlier draft.
I am grateful to Claude Viterbo for taking the time to discuss this work
with me and for his feedback. I am especially grateful to Yin Li. I have learnt a lot from our many discussions about problems related to Lagrangian capacity. This work would not have been possible without our
collaboration \cite{fll}. I thank Leonid Polterovich and Egor Shelukhin for bringing several relevant references to my attention.

\textbf{AI disclosure:} The main ideas and mathematical content of this paper are my own. I used ChatGPT $6$ Pro to proofread the manuscript and rephrase some passages to improve clarity and readability.

\section{Proof of  Theorem \ref{main-theorem}}
Our proof follows the strategy outlined in Faisal \cite[Remark 1.13]{sfe} together with Faisal-Li \cite[Corollary 14]{fll}.
We first prove the result for $\mathbb{CP}^n$ and then extend
the argument to closed monotone toric manifolds.

\begin{proof}[Proof for $\mathbb{CP}^n$]
We scale the Fubini--Study form form $\omega$ on $\mathbb{CP}^n$
so that complex lines have area $n+1$. Thus
$[\omega]=c_1(T\mathbb{CP}^n)$. Let $L\subset\mathbb{CP}^n$
be a closed aspherical Lagrangian that is integral
and spin. Consider the Hopf projection
\[
p\colon S^{2n+1}(n+1)\to \mathbb{CP}^n,
\]
where $S^{2n+1}(n+1)$ is the boundary of the closed ball
$B^{2n+2}(n+1)$ of capacity $n+1$. Set $\widetilde L=p^{-1}(L)$,  the restriction
$p|_{\widetilde L}\colon\widetilde L\to L$ is a principal
$S^1$-bundle. Note that
\begin{equation}\label{sphere-reduction}
p^*\omega=\omega_{\mathrm{std}}|_{S^{2n+1}(n+1)}.
\end{equation}
So the lift $\widetilde L$ is a closed Lagrangian.
The homotopy exact sequence of this bundle shows that
$\widetilde L$ is aspherical. Moreover, note that
\[
T\widetilde L
\cong (p|_{\widetilde L})^*TL
\oplus \ker(dp)=(p|_{\widetilde L})^*TL
\oplus \mathbb R.
\]
So $\widetilde L$ is also oriented and spin. We next show that $\widetilde L$ is integral.
Let $u\colon D^2\to B^{2n+2}(n+1)$ be a smooth disk with
boundary on $\widetilde L$. Since $S^{2n+1}(n+1)$ is simply
connected, the boundary of $u$ also bounds a disk $v$ in
this sphere. We can deform $u$ to $v$ via a smooth homotopy of disks with boundary on $\widetilde L$. Thus, by Stokes' theorem and (\ref{sphere-reduction}), we have
\[
\int_{D^2}u^*\omega_{\mathrm{std}}
=
\int_{D^2}v^*\omega_{\mathrm{std}}
=
\int_{D^2}(p\circ v)^*\omega
\in\mathbb Z,
\]
where the last step follows from the integrality of $L$ in $\mathbb{CP}^n$.
Thus $\widetilde L$ is integral, and
\[
A_{\mathrm{min}}
\bigl(\widetilde L;B^{2n+2}(n+1)\bigr)\geq 1.
\]

On the other hand, the capacity computation
\cite[Corollary 12]{fll} gives
\[
A_{\mathrm{min}}
\bigl(\widetilde L;B^{2n+2}(n+1)\bigr)
\leq
C^{\mathrm{AL}}\bigl(B^{2n+2}(n+1)\bigr)
=
\frac{n+1}{n+1}
=1.
\]
Therefore $\widetilde L$ has minimal symplectic area $1$
and is extremal in this ball. We now apply \cite[Corollary 14]{fll} to
\[
B^{2n+2}(n+1)
=
E^{2(n+1)}(n+1,\ldots,n+1).
\]
It follows that $\widetilde L$ intersects the diagonal
product torus 
\[\overbrace{S^1(1)\times \cdots \times S^1(1)}^{n+1 \text{ times}}\subset \partial B^{2n+2}(n+1).\]
Under the Hopf projection,
this product torus maps to the monotone Clifford torus
$T_{\mathrm{mon}}\subset\mathbb{CP}^n$.
Since $p(\widetilde L)=L$, projecting an intersection
point gives
\[
L\cap T_{\mathrm{mon}}\neq\varnothing.
\]
\end{proof}
 We now prove the general case. Let $(M,\omega,\mu)$ be a closed $2n$-dimensional
monotone toric symplectic manifold with $[\omega]=c_1(TM)$. Let $d$ be the number of facets of the moment polytope of $M$. The Delzant construction \cite{tdc, csb}, which we recall below, finds a subset $Z \subset \mathbb{C}^d$ that is a regular level set of the moment map for the Hamiltonian $N$-action on $\mathbb{C}^d$, where $N\simeq T^{d-n}\subset T^d$. The restriction of this action to $Z$ is free, and the quotient $Z/N$ is a closed toric symplectic manifold that is equivariantly symplectomorphic to $M$. In particular, the symplectomorphism maps the monotone toric fiber $T_{\mathrm{mon}}$ to the monotone toric fiber in $Z/N$. Therefore, it is enough to prove that every integral closed aspherical spin Lagrangian $L$ in $Z/N$ meets the monotone toric fiber. 

\begin{proof}[Proof of the general case]
We carry out the argument in the following steps.
\begin{itemize}
\item[Step 1.] 
We start by recalling the Delzant construction \cite{tdc}. We follow the exposition of Cannas da Silva 
\cite[Sections 29.1--29.3]{csb} with the convention
that the normal vectors to the facets point inward.

Let $\Delta=\mu(M)\subset(\mathbb{R}^n)^*$ be the moment polytope.
Suppose that $\Delta$ has $d$ facets, and let
$v_1,\ldots,v_d\in\mathbb{Z}^n$ be primitive inward normal vectors to these facets.
Since $[\omega]=c_1(TM)$, we can translate the moment map so that
\[
\Delta=\{x\in(\mathbb{R}^n)^*:
          \ell_i(x)\geq 0 \text{ for } i=1,\ldots,d\},
\qquad
\ell_i(x)=1+\langle x,v_i\rangle.
\]
The monotone toric fiber is now
$T_{\mathrm{mon}}=\mu^{-1}(0)$.

Define
\[
\pi:\mathbb{R}^d\longrightarrow\mathbb{R}^n,
\qquad
\pi(e_i)=v_i,
\]
where $e_1,\ldots,e_d$ are the standard basis vectors. At each
vertex of $\Delta$, the normals $v_i$  to the $n$ facets meeting there
span $\mathbb{Z}^n$. Hence
$\pi(\mathbb{Z}^d)=\mathbb{Z}^n$. The map $\pi$ induces a
surjective homomorphism $T^d\to T^n$, also denoted by $\pi$.
Its kernel $N$ is a connected torus of dimension $d-n$.

Let $\mathfrak n$ be the Lie algebra of $N$. The exact sequence
of tori and the corresponding sequence of Lie algebras are
\[
0\longrightarrow N\xrightarrow{i}T^d
  \xrightarrow{\pi}T^n\longrightarrow 0,
\qquad
0\longrightarrow\mathfrak n\xrightarrow{i}\mathbb{R}^d
  \xrightarrow{\pi}\mathbb{R}^n\longrightarrow 0.
\]
The dual of the second sequence is
\[
0\longrightarrow(\mathbb{R}^n)^*
  \xrightarrow{\pi^*}(\mathbb{R}^d)^*
  \xrightarrow{i^*}\mathfrak n^*\longrightarrow 0,
\]
where $i^*$ restricts a linear functional on $\mathbb{R}^d$ to $\mathfrak n$.

Consider the standard Hamiltonian $T^d$-action on $\mathbb{C}^d$ which is given by rotating each coordinate.
For $z=(z_1,\ldots,z_d)$, write $\rho_i(z)=\pi|z_i|^2$. The  moment map for this action is
\[
\phi:\mathbb{C}^d\longrightarrow(\mathbb{R}^d)^*,
\qquad
\phi(z)=\bigl(\rho_1(z)-1,\ldots,\rho_d(z)-1\bigr).
\]
The Hamiltonian $T^d$-action on $\mathbb{C}^d$  restricts to a Hamiltonian $N$-action of the subtorus $N$. The moment map for the latter action is $i^*\circ\phi$. To compute this map, 
choose a basis $c^1,\ldots,c^{d-n}$ of the lattice
$\mathfrak n\cap\mathbb{Z}^d$, and write
$c^a=(c_1^a,\ldots,c_d^a)$. Then 
\begin{equation}\label{definingeq}
i^*\circ\phi(z)=(H_1(z),\dots, H_{d-n}(z))
\end{equation}
where
\[
H_a(z)=\langle(i^*\circ\phi)(z),c^a\rangle
      =\sum_{i=1}^d c_i^a\bigl(\rho_i(z)-1\bigr)=\sum_{i=1}^d c_i^a\bigl(\pi|z_i|^2-1\bigr),
\qquad a=1,\ldots,d-n.
\]

Set $Z=(i^*\circ\phi)^{-1}(0)$. By the dual exact sequence above,
$z\in Z$ if and only if $\phi(z)=\pi^*x$ for some
$x\in(\mathbb{R}^n)^*$. Evaluating the equation $\phi(z)=\pi^*x$  on the basis $e_i$ of $\mathbb{R}^d$ gives
\[
\rho_i(z)-1=\langle x,v_i\rangle \qquad \text{for all} \qquad i=1,2,\dots, d.
\]
In particular $x\in \Delta$. Hence given $z\in Z$ there is some $x\in \Delta\subset (\mathbb{R}^n)^*$ such that 
\[\rho_i(z)=\ell_i(x)\qquad \text{for all} \qquad i=1,2,\dots, d.\]
Moreover, for a given $z\in Z$, such an $x\in\Delta$ is unique: if two different $x$ and $x'$  satisfy these equations, then $\langle x-x',v_i\rangle=0$ for every $v_i$. Since the vectors $v_i$ span $\mathbb{R}^n$, we have $x=x'$. Also note that the whole $T^d$-orbit in $Z$ containing $z$ determines the same $x\in \Delta$. Thus
\begin{equation}\label{alternative-presentation}
Z=(i^*\circ\phi)^{-1}(0)=\bigl\{z\in\mathbb{C}^d:
   \text{ there is an }x\in\Delta\text{ such that }
   \rho_i(z)=\ell_i(x)\text{ for every }i\bigr\}.	
\end{equation}

By the Delzant construction, $0$ is a regular value of
$i^*\circ\phi$, and $N$ acts freely on $Z$. The quotient
$M_\Delta=Z/N$ is a closed symplectic toric manifold with moment
map $\mu_\Delta$ and moment polytope $\Delta$. We identify $M_\Delta$ with $M$ by an
equivariant symplectomorphism.

With this identification, let $p:Z\to M$ be the quotient map, which is a principal $N$-bundle,  and
let $j:Z\to \mathbb{C}^d$ be the inclusion. The reduced
symplectic form and the moment map satisfy
\begin{equation}\label{reduction}
j^*\omega_{\mathrm{std}}=p^*\omega,
\qquad
\rho_i(z)=\ell_i\bigl(\mu(p(z))\bigr),
\end{equation}
for all $ i=1,\ldots,d,$ where $\omega_{\mathrm{std}}$ is the standard symplectic form on $\mathbb{C}^d$.

Recall that $T_{\mathrm{mon}}=\mu^{-1}(x)$ for  $x=0\in \Delta$.  Since $\ell_i(0)=1$ for every $i$, we obtain
\begin{equation}\label{diagt}
p^{-1}(T_{\mathrm{mon}})
=\{z\in Z\subset \mathbb{C}^d:\rho_i(z)=1\text{ for every }i\}
=\overbrace{S^1(1)\times \cdots \times S^1(1)}^{d \text{ times}}=:T_{\mathrm{diag}}.
\end{equation}
Thus, under the principal $N$-bundle  $p:Z\to M$, the monotone toric fiber $T_{\mathrm{mon}}$ lifts to the product torus $S^1(1)^d \subset Z \subset \mathbb{C}^d$ of minimal symplectic area $1$.

\item[Step 2] Let  $L\subset M$ be a closed aspherical  Lagrangian which is integral and spin. Let $\widetilde L=p^{-1}(L)$. The map $p|_{\widetilde L}: \widetilde L\to L$ gives a principal $N$-bundle over $L$.  Hence $\widetilde L$ is closed and connected. In this step, we prove that $\widetilde L$ is an aspherical Lagrangian that admits a spin structure. 

Note that the dimension of $\widetilde L$ is $n+(d-n)=d$. If $w_1,w_2\in T_z\widetilde L$, then $dp(w_1),dp(w_2)\in T_{p(z)}L$. By (\ref{reduction}), we have
\[
 \omega_{\mathrm{std}}(w_1,w_2)=\omega(dp(w_1),dp(w_2))=0.
\]
Thus $\widetilde L$ is a Lagrangian submanifold of $\mathbb{C}^d$. For every $k\geq2$, the homotopy exact sequence of this bundle contains
\[
 \pi_k(N)\longrightarrow\pi_k(\widetilde L)\longrightarrow\pi_k(L).
\]
Since both $N$ and $L$ are aspherical, so $\pi_k(N)=\pi_k(L)=\pi_k(\widetilde L)=0$ for all $
k \geq 2$. Thus, $\widetilde L$ is aspherical.  

Also note that 
\[
 T\widetilde L\cong \ker(dp|_{\widetilde L})\oplus(p|_{\widetilde L})^*TL=\mathbb{R}^{d-n} \oplus(p|_{\widetilde L})^*TL.
\]
Thus $\widetilde L$ is also oriented and spin.

\item[Step 3] In this step we compute the minimal symplectic area of the lifted Lagrangian $\widetilde L$. We aim to prove that for any contractible domain $X\subset \mathbb{C}^d$  containing $\widetilde L$
\[A_{\min}(\widetilde{L};X)=A_{\min}(\widetilde{L};Z)=A_{\min}(L;M).\]
In particular, $\widetilde{L}$ is integral in $X$ and $Z$ whenever $L$ is integral.

We begin by proving
\[A_{\min}(\widetilde{L};Z)=A_{\min}(L;M).\]
 To prove this, it is enough to prove that
\begin{equation}\label{areas}
 \omega_{\mathrm{std}}\bigl(\pi_2(Z,\widetilde L)\bigr)
 =\omega\bigl(\pi_2(M,L)\bigr).
\end{equation}
Take a smooth relative disk $f:(D^2,\partial D^2)\to(Z,\widetilde L)$.  We can project it to $M$ and get a smooth relative disk $p\circ f: (D^2,\partial D^2)\to (M,L)$.   Let $d\lambda_{\mathrm{std}}=\omega_{\mathrm{std}}$. By (\ref{reduction}) we have
\[
 \int_{D^2} f^*\omega_{\mathrm{std}}
 =\int_{D^2}(p\circ f)^*\omega .
\]
Thus, every smooth disk in $Z$ with boundary on $\widetilde L$ projects to a smooth disk in $M$ with boundary on $L$ and has the same symplectic area. 

Conversely, given $u:(D^2,\partial D^2)\to(M,L)$, pull back the bundle $Z\to M$ to $D^2$ via $u$. This principal $N$-bundle is trivial since the disk is contractible. A section of it gives a lift $v:D^2\to Z$ of $u$. Its boundary lies in $p^{-1}(L)=\widetilde L$. Equation (\ref{reduction}) gives $\int v^*\omega_{\mathrm{std}}=\int u^*\omega$, proving the reverse inclusion in (\ref{areas}).

Next, we prove that
\[A_{\min}(\widetilde{L};X)=A_{\min}(\widetilde{L};Z).\]
Suppose for the moment that $Z$ is simply connected. For any 
smooth disk  $f:(D^2,\partial D^2)\to(\mathbb C^d,\widetilde L)$, there is a smooth disk
$v:D^2\to Z$ with the same boundary as $f$. By Stokes'
theorem,
\[
  \int_{D^2}f^*\omega_{\mathrm{std}}
  =\int_{\partial D^2}f^*\lambda_{\mathrm{std}}
  =\int_{D^2}v^*j^*\omega_{\mathrm{std}}
   .
\]
Conversely, a disk in $Z$ can be viewed as a disk in $\mathbb C^d$
by composing with $j$. Together with \eqref{areas}, this gives
\[
  \omega_{\mathrm{std}}\bigl(\pi_2(\mathbb C^d,\widetilde L)\bigr)
  = \omega_{\mathrm{std}}\bigl(\pi_2(Z,\widetilde L)\bigr)=\omega\bigl(\pi_2(M,L)\bigr).
\]
The same equality holds with $\mathbb C^d$ replaced by any
contractible domain in $\mathbb C^d$ containing $\widetilde L$.

We now show that $Z$ is simply connected. Following the argument of Gitler--L\'opez de Medrano \cite[Page 1503--1504]{gls}, we prove that $\pi_1(Z)=0$. Let
$F_i:=\{x\in\Delta:\ell_i(x)=0\}$ be the $i$th facet of $\Delta$ and set
\[
  D_i:=\{z\in Z:z_i=0\},\qquad
  Z^\circ=Z\setminus\bigcup_{i=1}^d D_i .
\]
Over the interior $\Delta^\circ$, all coordinate radii of the corresponding points in $Z$ are positive by (\ref{alternative-presentation}).  The polar-coordinate map
\[
 \Phi: (x,u_1,\ldots,u_d)\longmapsto
  \left(\sqrt{\ell_1(x)/\pi}\,u_1,\ldots,
        \sqrt{\ell_d(x)/\pi}\,u_d\right),
  \qquad u_i\in S^1,
\]
identifies $\Delta^\circ\times T^d$ with $Z^\circ$. This map extends to a continuous surjection $\Delta\times T^d\to Z$, so $Z$ is
path connected.

Each $D_i$ is a smooth submanifold of $Z$ of real codimension two. To show this, 
consider the map $p_i:Z\subset \mathbb{C}^d\to \mathbb{C}$:
 $(z_1,\dots, z_d) \to z_i$. Note that $D_i=p_i^{-1}(0)$. So it is enough to show that $0$ is a regular value of $p_i$. Without loss of generality, we take $i=1$. Fix $z\in p_1^{-1}(0)$, we want to show that for any $w\in \mathbb{C}$ we have $(w,0,\dots,0)\in  T_zZ$. This is enough to conclude $(dp_1)_z:T_zZ\to \mathbb{C}$ is surjective for every $z\in p_1^{-1}(0)$.
 
Recall that by (\ref{definingeq}) we have  $Z=H^{-1}(0)$, where
$H=(H_1,\ldots,H_{d-n})$ and each $H_a$ is a linear combination
of the functions $\pi|z_j|^2$ plus a constant. Since $0$ is a
regular value of $H$, we have
\[
T_zZ=\bigcap_{a=1}^{d-n}\ker dH_a(z)
\qquad\text{for every }z\in Z.
\]

Fix $z\in Z$ with $z_1=0$. For any $w\in\mathbb{C}$, take
$v=(w,0,\ldots,0)\in T_z\mathbb{C}^d$. For each $j$, we have
\[
d\bigl(\pi|z_j|^2\bigr)_z(v)
=0,
\]
because $z_1=0$ and $v_j=0$ for $j\geq 2$. Thus
$dH_a(z)(v)=0$ for every $a$, so $v\in T_zZ$. It follows that $(dp_1)_z(v)=w$. Hence $(dp_1)_z(v):T_zZ\to\mathbb{C}$
is surjective at every $z\in p^{-1}(0)$. Thus, each $D_i$ is a smooth submanifold of $Z$ of real codimension two.

Fix $x_0\in\Delta^\circ$ and choose a base point $z_0$ on the torus $T_{x_0}:=\Phi(\{x_0\}\times T^d)$, say $z_0=\Phi(x_0,1,\dots, 1)$. We want to compute $\pi_1(Z,z_0)$. Every loop in $Z$ based at $z_0$ can be perturbed via based loops to a loop in $Z^{o}$ based at $z_0$. Indeed, by transversality, every based
loop in $Z$ can be perturbed, keeping its base point fixed, to be
transverse to each of the finitely many divisors $D_i$. Since a loop has
dimension one and each $D_i$ has codimension two, the perturbed loop
can be made to miss every $D_i$. Consequently, the inclusion $\iota: Z^\circ \to  Z$
induces a surjection on fundamental groups. Since $\Delta^\circ$ is
convex, by the above dentification of $Z^\circ$ with $\Delta^\circ\times T^d$ $,\pi_1(Z^\circ,z_o)$ is generated by the $d$ coordinate circles
in the torus $T_{x_0}\subset Z$.

Next, we exhibit a disk in $Z$ bounded by the $i$th coordinate circle on $T_{x_0}$.
Choose $y_i$ in the interior of the facet $F_i$. Choose the line segment on $\Delta$ from $x_0$ to $y_i$. Under the map $\Phi$, this corresponds to a disk in $Z$ whose boundary is the $i$-th coordinate circle on $T_{x_0}$. To be more precise, for
$w\in D^2=\{w\in\mathbb C:|w|\leq1\}$, set
\[
  x(w)=(1-|w|^2)y_i+|w|^2x_0
\]
and define $u=(u_1,\dots, u_d):D^2\to\mathbb{C}^d$ by
\[
u_i(w)=w\sqrt{\ell_i(x_0)/\pi},\ 
  u_k(w)=\sqrt{\ell_k(x(w))/\pi}\quad(k \neq
  i).
\]
Note that $\ell_i(y_i)=0$ because $y_i\in F_i$. Since $\ell_i$ is affine, we have
$\ell_i(x(w))=|w|^2\ell_i(x_0)$. Thus
$\pi|u_k(w)|^2=\ell_k(x(w))$ for every $k$, so $u(D^2)\subset Z$. The boundary of $u$ is the $ i$-th coordinate circle
in the torus $T_{x_0}\subset Z$. Thus the inclusion $\iota_*:\pi_1(Z^\circ,z_0)\to \pi_1(Z,z_0)$ vanishes identically. By the
surjectivity we proved above, we have $\pi_1(Z,z_0)=0$.

\item[Step 4] We now find an ellipsoid whose boundary contains $Z$. 
For $z\in Z$, set $x=\mu(p(z))$. Take any real numbers $b_1,\ldots,b_d$ and note that  by \eqref{reduction} we have
\[
\sum^d_j b_j\pi|z_j|^2=\sum^d_j b_j\rho_j(z)
=
\sum^d_j b_j\ell_j(x)
=
\sum^d_j b_j+
\left\langle x,\sum^d_j b_jv_j\right\rangle.\]
Suppose for the moment that we can choose  $b_1,\ldots,b_d$ to be all positive numbers such that
\begin{equation}\label{weights}
\sum_{j=1}^d b_jv_j=0,
\qquad
\sum_{j=1}^d b_j=1.
\end{equation}
Then we notice that for  $z\in Z$, we have
\[
\sum^d_j b_j\pi|z_j|^2=\sum^d_j b_j\rho_j(z)
=
\sum^d_j b_j\ell_j(x)
=
\sum^d_j b_j+
\left\langle x,\sum^d_j b_jv_j\right\rangle=1\]
It follows that $Z\subset\partial E^{2d}(1/b_1,\ldots,1/b_d)$, where
\[
E^{2d}(1/b_1,\ldots,1/b_d)=
\left\{
z\in\mathbb{C}^d:
\sum_{j=1}^d b_j\pi|z_j|^2\leq1
\right\}.
\]

The diagonal product torus in $\partial E^{2d}(1/b_1,\ldots,1/b_d)$ is $S^1(r)^d$, where $r$ is the diagonal of this ellipsoid as a toric domain, and its value is 
\[r=\bigg(\frac{1}{1/b_1}+\dots+\frac{1}{1/b_d}\bigg)^{-1}=\bigg(\sum_{j=1}^d b_j\bigg)^{-1}.\]
Since $\sum^d_j b_j=1$, the diagonal product
torus of $\partial E^{2d}(1/b_1,\ldots,1/b_d)$ is exactly $T_{\mathrm{diag}}=S^1(1)^d$ given by 
(\ref{diagt}), the lift of the monotone toric fiber $T_{\mathrm{mon}}$. 

It remains to prove the existence of the positive numbers $b_1,\dots, b_d$ satisfying (\ref{weights}). Following  Abreu--Macarini \cite[Lemma 4.8]{am},  let $C$ be the cone generated by normal vectors $v_1,\ldots,v_d$ with nonnegative
coefficients. We first show that $C=\mathbb{R}^n$. Suppose, on the contrary, that there exists $w\in \mathbb{R}^n\setminus C$.
Since $C$ is a closed convex cone, by the separating hyperplane theorem, there is a nonzero $y\in(\mathbb{R}^n)^*$ and a real number $a$ such that
\[\langle y,w\rangle<a\leq \langle y,c\rangle\]
for all $c\in C$. In particular, 
\[\langle y,tv_j\rangle=t\langle y,v_j\rangle\geq a>-\infty\] for every $j$ and all $t\geq 0$. This implies $\langle y,v_j\rangle\geq 0$ for every $j$. Thus
\[
\ell_j(ty)=1+t\langle y,v_j\rangle\geq 1
\qquad\text{for all }j.
\]
Hence $ty\in \Delta$ for every $t\geq 0$. This contradicts the boundedness
of $\Delta$, so we must have $C=\mathbb{R}^n$. 

The vector $-\sum_{j=1}^d v_j$ belongs to $C$. Choose
 $a_j\geq 0$ such that
\[
-\sum_{j=1}^d v_j=\sum_{j=1}^d a_jv_j.
\]
Moving all terms to one side gives
\[
\sum_{j=1}^d(1+a_j)v_j=0.
\]
Each coefficient $1+a_j$ is positive. Setting
\[
b_j=\frac{1+a_j}{\sum_{k=1}^d(1+a_k)}
\]
gives  $\sum_{j=1}^d b_j=1$ and $\sum_{j=1}^d b_jv_j=0$.

\item[Step 5] Since $\widetilde L\subset Z\subset \partial E^{2d}(1/b_1,\ldots,1/b_d)$ is integral, we have
\[
A_{\mathrm{min}}
\bigl(\widetilde L;E^{2d}(1/b_1,\ldots,1/b_d)\bigr)\geq 1.
\]

On the other hand, 
\cite[Corollary 12]{fll} gives
\[
A_{\mathrm{min}}
\bigl(\widetilde L;E^{2d}(1/b_1,\ldots,1/b_d)\bigr)
\leq
C^{\mathrm{AL}}\bigl(E^{2d}(1/b_1,\ldots,1/b_d)\bigr)
=
\bigg(\sum_{j=1}^d b_j\bigg)^{-1}
=1.
\]
Therefore, the minimal symplectic area of $\widetilde L$ is $1$. Thus, $\widetilde L$ is a closed aspherical Lagrangian in this ellipsoid which is spin and extremal. We now apply \cite[Corollary 14]{fll} to
\[
E^{2d}(1/b_1,\ldots,1/b_d)
\]
to conclude that $\widetilde L$ intersects the diagonal
product torus $S^1(1)^{d}$. Under the projection $p: Z\to M$,
this product torus maps to the monotone toric fiber
$T_{\mathrm{mon}}\subset M$.
Since $p(\widetilde L)=L$, projecting an intersection
point gives
\[
L\cap T_{\mathrm{mon}}\neq \emptyset .
\]
This completes our proof.
\end{itemize}
\end{proof}
\begin{remark}\label{Lag-cap-monotone}
Let $(M,\omega)$ be a closed monotone toric manifold, with
$[\omega]=c_1(TM)$. It follows from the above proof that 
\[C^{\mathrm{AL}}(M,\omega)=C^{\mathrm{AL}}\bigl(E^{2d}(1/b_1,\ldots,1/b_d)\bigr)
=1.\]
In particular, every integral Lagrangian torus in $M$ is extremal. 
\end{remark}
\section{Proof of Theorem \ref{intersection-gen}}
In this section we prove Theorem \ref{intersection-gen}. \begin{proof}[Proof of Theorem \ref{intersection-gen}]

The Delzant construction described above gives a principal
$N$-bundle $p:Z\to M$, where
\[
Z=\bigl\{z\in\mathbb{C}^d:
\text{ there is an }x \in\Delta
\text{ such that }\pi|z_i|^2=\ell_i(x)
\text{ for }i=1,\ldots,d\bigr\}.
\]
Let $j:Z\hookrightarrow\mathbb{C}^d$ be the inclusion, and let
$\omega_{\mathrm{std}}$ be the standard symplectic form on
$\mathbb{C}^d$. By \eqref{reduction},
\[
j^*\omega_{\mathrm{std}}=p^*\omega,
\qquad
\pi|z_i|^2=\ell_i\bigl(\mu(p(z))\bigr),
\quad i=1,\ldots,d.
\]
For each $z\in Z$, the point $x\in \Delta$ in the definition of $Z$
is uniquely determined and equals $\mu(p(z))$. 

Let $L\subset M$ be a closed aspherical Lagrangian that is spin, and let
$\widetilde L=p^{-1}(L)$. As in the  construction above,
$\widetilde L$ is a closed  aspherical Lagrangian in
$\mathbb{C}^d$ and is spin. By Step $3$ of the preceding proof, for any contractible subset $X\subset \mathbb{C}^d$ containing $\widetilde{L}$ we have that 
\[A_{\min}(\widetilde{L};X)=A_{\min}(\widetilde{L};Z)=A_{\min}(L;M).\]
In particular, $A_{\min}(L;M)<\infty$ by \cite{fll}.

We want to prove that $\mu(L)\cap S_L\neq\emptyset$. If $A_{\min}(L;M)=0$, then this holds  because in this case $S_L=\Delta$. So we assume $0<a:=A_{\min}(L;M)<\infty$. 

From the definition of $S_L$,  it follows that for any $z\in Z\setminus p^{-1}(\mu^{-1}(S_L))$ we have
\begin{equation}\label{non-intersect}
	\min_{1\leq i\leq d}\pi|z_i|^2<a.
\end{equation}
Suppose, on the contrary, that $\mu(L)\cap S_L=\varnothing$.  Then by (\ref{non-intersect}) we have
\[\min_{1\leq i\leq d}\pi|z_i|^2<a.\] 
for every
$z\in\widetilde L$. Since $\widetilde L$ is compact, there is
some $0<\epsilon<1$ such that
\[
\min_{1\leq i\leq d}\pi|z_i|^2<a-\epsilon
\qquad\text{for every }z\in\widetilde L.
\]
Thus $\widetilde L$ lies in the interior of the union of cylinders
\[
N^{2d}(a-\epsilon)
=\bigcup_{i=1}^d
\bigl\{z\in\mathbb{C}^d:\pi|z_i|^2\leq a-\epsilon\bigr\}.
\]
Choose a smooth bounded star-shaped domain $X$ such that
\[
\widetilde L\subset\operatorname{int}X
\qquad\text{and}\qquad
X\subset\operatorname{int}N^{2d}(a-\epsilon).
\]
 By \cite[Theorem 10]{fll},
\[
a=A_{\min}( L;M)= A_{\min}(\widetilde L;X)
\leq \inf_{k\geq 1}\frac{C_k^{\mathrm{GH}}(X)}{k}.
\]
By monotonicity of the Gutt--Hutchings capacities,
\[
\inf_{k\geq 1}\frac{C_k^{\mathrm{GH}}(X)}{k}
\leq
\inf_{k\geq 1}
\frac{C_k^{\mathrm{GH}}\bigl(N^{2d}(a-\epsilon)\bigr)}{k}.
\]
By \cite[Lemma 1.19]{ghs}, the last infimum is
\[
\inf_{k\geq 1}\frac{(a-\epsilon)(d+k-1)}{k}
=a-\epsilon.
\]
This gives $a\leq a-\epsilon$, a contradiction. Therefore
$\mu(L)\cap S_L \neq\emptyset $. This completes our proof.
\end{proof}

\bigskip
\noindent
\textsc{Shah Faisal}\\
School of Mathematics, Institute for Advanced Study\\
Princeton, NJ 08540, USA\\
Email: sfaisal@ias.edu, shahmath19@gmail.com
\end{document}